\documentclass[letterpaper, 10 pt, conference]{ieeeconf}  

\IEEEoverridecommandlockouts                              

\usepackage{cite}

\usepackage{graphics} 
\usepackage[caption=false,font=footnotesize]{subfig}
\usepackage{epsfig} 
\usepackage{mathptmx} 
\usepackage{times} 
\usepackage{amsmath} 
\usepackage{amssymb}  
\usepackage{amsfonts} 
\let\labelindent\relax
\usepackage{enumitem}
\usepackage{tikz}
\makeatletter
\let\NAT@parse\undefined
\makeatother
\usepackage{hyperref}
\hypersetup{
    colorlinks=true,
    linkcolor=blue,
    citecolor=blue,
    urlcolor=blue
}

\newtheorem{proposition}{Proposition}
\newtheorem{corollary}{Corollary}

\newtheorem{definition}{Definition}
\newtheorem{remark}{Remark}

\newcommand{\dist}{\operatorname{dist}}

\newcommand{\Bc}[1]{ B_{#1}}

\newcommand{\xb}{\bar{x}}
\newcommand{\umin}{u_{\min}}      \newcommand{\umax}{u_{\max}}
\newcommand{\tmin}{\tau_{\min}}   \newcommand{\tmax}{\tau_{\max}}
\newcommand{\Tmin}{\Theta_{\min}} \newcommand{\Tmax}{\Theta_{\max}}
  
\newcommand{\cone}{\operatorname{cone}}

\title{\LARGE \bf
Necessary Conditions for Nonlocal Return Excursions under Zero-Excluding Input Constraints
}

\author{Amal Bouazza$^{1,2,\ast}$, Mustapha Oudani$^{2}$  and Mohamed Boutayeb$^{1,2}$
\thanks{$^{1}$ A.~Bouazza and M.~Boutayeb are with University of Lorraine,
CNRS, CRAN, 54000 Nancy, France.
{\tt\footnotesize amal.bouazza@univ-lorraine.fr;
mohamed.boutayeb@univ-lorraine.fr}}%
\thanks{$^{2}$ A.~Bouazza, M.~Oudani and M.~Boutayeb are with 
International University of Rabat, TICLab, Sala Al Jadida, 11100, Morocco.
{\tt\footnotesize amal.bouazza@uir.ac.ma;
mustapha.oudani@uir.ac.ma; mohamed.boutayeb@uir.ac.ma}}%
\thanks{$^{\ast}$ Corresponding author.}%
}

\begin{document}

\bstctlcite{IEEEexample:BSTcontrol}

\maketitle
\thispagestyle{empty}
\pagestyle{empty}

\begin{abstract}
For control-affine systems with bounded zero-excluding inputs of prescribed sign, a local one-sided obstruction arises at reference states where the origin is not a feasible velocity. Nonlocal return excursions may nevertheless exist, including through recurrence mechanisms, but existing results do not quantify their time or excursion. We derive recurrence-independent necessary conditions for exact reverse transfers. Any such transfer must enter a barrier-reversal region and satisfy a convex-hull average-velocity condition, whose time-free form yields a covector certificate of impossibility. We further establish an explicit lower bound on the reverse-transfer time. The results are assessed on a positive-input Duffing oscillator, its purely cubic counterpart, and a cable-suspended mass, using exact and minimum-time returns as benchmarks and prescribed workspaces for a priori screening. A chemostat example shows that barrier reversal for one covector need not suffice, with impossibility detected by another covector.
\end{abstract}
\section{Introduction}
\label{sec:introduction}

Many controlled mechanical and robotic systems are subject to
unilateral or sign-definite actuation constraints. Cable-driven
parallel robots constitute a representative example, since cables
can transmit tensile forces but cannot push
\cite{dhakate2025carosac,jin2023new}. Related one-sided actuation
mechanisms also arise in robotic systems equipped with
unidirectional thrusters \cite{perozo2022optimal}. In such settings,
the admissible control set may exclude the origin, so that
arbitrarily small signed variations around zero are not available.

This feature has important consequences for local controllability.
Classical local controllability results are often formulated around
an admissible equilibrium control and rely on control variations in
a neighborhood of that control, which, after recentering, provide
admissible perturbations of both signs
\cite{giraldi2024necessary}. Results specifically addressing
unilateral inputs may allow nonnegative controls while retaining
the zero input as admissible \cite{goodwine1996controllability},
whereas other developments relax neighborhood assumptions while
still requiring the origin to belong to the convex hull of the
admissible control set \cite{caillau2025controllability}. For linear
systems, positive controllability has classical characterizations
\cite{brammer1972controllability,saperstone1971controllability}.
These results do not directly address the one-sided obstruction
arising at reference states where
$0\notin\mathcal V(\bar x)$, nor the quantitative cost of
overcoming it through a nonlocal excursion.

In our previous work
\cite{bouazza2026small,bouazza2026feasible}, we studied nonlinear
control-affine systems under zero-excluding asymmetric input
constraints. When the origin lies outside the instantaneous
feasible-velocity set at a reference state, a separating covector
induces a local scalar functional that is strictly increasing along
every admissible trajectory remaining in a sufficiently small
neighborhood. This construction can be viewed as a linear
barrier certificate for non-reachability
\cite{prajna2004safety}. The resulting one-sided monotonicity
prevents small-time local controllability and, more specifically,
rules out confined positive-time returns to the reference state.

The local nature of this obstruction leaves open a question raised
in~\cite{bouazza2026feasible} but not treated there, nor
in~\cite{bouazza2026small}. A trajectory that cannot reverse its
progress inside the obstruction neighborhood may first leave it,
exploit the nonlinear dynamics away from the reference state, and
subsequently return. Although the control sign cannot be reversed,
the drift and control vector fields may combine outside the local
obstruction region to generate directions that are unavailable
locally. Local irreversibility therefore does not imply global
impossibility of finite-time return.

The existence of such returns is also related to classical
controllability results for systems with recurrent drift. After
recentering the input at an interior point
$u_0\in\operatorname{int}\Omega$, the shifted input set contains a
neighborhood of the origin. If the recentered drift
$f_0+\sum_i u_{0,i}g_i$ is Poisson stable and the Lie algebra rank
condition holds, controllability follows
\cite{lobry1974controllability,bonnard1981controlabilite,
jurdjevic1997geometric}, while
\cite{caillau2025controllability} extends this line of results to
periodic drift. Such results establish existence under recurrence
assumptions, but they do not quantify the time or excursion required
for a return and do not apply when the recentered drift is not
recurrent. Accordingly, the novelty pursued here is not the mere
existence of return trajectories, but the necessary geometric and
quantitative constraints that every admissible reverse transfer
must satisfy.

This paper studies nonlocal return excursions for nonlinear
control-affine systems whose inputs are confined to a compact
zero-excluding box with a common prescribed sign. Starting from a
reference state $\bar x$, a local admissible forward motion reaches
a nearby state $x^\star$, and we ask what any admissible reverse
transfer from $x^\star$ back to $\bar x$ must accomplish. The main
contribution is quantitative. Proposition~\ref{prop:time} provides
an explicit lower bound on the reverse-transfer time, separating
the contributions of exit and reentry of the obstruction
neighborhood, compensation of the accumulated barrier level, and
transit to the reversal region. The bound rests on two necessary
conditions. First, every exact reverse transfer must spend a
positive amount of time in a barrier-reversal region where the
separating functional can decrease
(Proposition~\ref{prop:barrier-reversal}). Second, its average
velocity $(\xb-x^\star)/T_r$ must belong to the closed convex hull
of the admissible velocities over the visited region
(Proposition~\ref{prop:average-velocity}). The latter admits a
time-free form (Corollary~\ref{cor:time_free}), which yields a
covector-based impossibility certificate: if a direction exists
whose barrier cannot reverse over the visited region while
separating the required displacement, then no such return can
occur. Unlike recurrence-based existence results, these conditions
apply to every admissible reverse transfer and require no
recurrence of the drift.

The results are evaluated on three examples with analytically
established exact returns: a positive-input Duffing oscillator, its
purely cubic counterpart, whose linearization admits no return, and
a cable-suspended mass with minimum tension. The resulting bounds
are compared with numerically computed minimum-time returns and
with a naive distance-over-speed estimate, and are also evaluated
over workspaces fixed a priori. A complementary chemostat example
shows that a nonempty reversal region associated with one covector
does not guarantee return; the obstruction is instead revealed by
the time-free covector condition of
Corollary~\ref{cor:time_free}.

The remainder of the paper is organized as follows.
Section~\ref{sec:problem} recalls the problem setting and the local
obstruction. Section~\ref{sec:reversal} derives the necessary
conditions and quantitative bounds.
Section~\ref{sec:validation} presents the examples and numerical
comparisons, and Section~\ref{sec:conclusion} concludes.

\section{Problem Formulation}
\label{sec:problem}
Let $D\subset\mathbb{R}^n$ be an open domain and consider the
control-affine system
\begin{equation}
\label{eq:system}
    \dot x(t)
    =
    F(x(t),u(t))
    :=
    f_0(x(t))
    +
    \sum_{i=1}^{m}u_i(t)g_i(x(t)),
\end{equation}
where $f_0,g_1,\ldots,g_m$ are $C^1$ vector fields on $D$ and
$$u(t)\in\Omega:=\prod_{i=1}^m[u_{i,\min},u_{i,\max}]\subset\mathbb R^m$$ is a compact, convex, zero-excluding input
box. Throughout the paper, all control components have the same
prescribed nonzero sign; we focus on the strictly positive case
\begin{equation*}
\label{eq:positive}
    0<u_{i,\min}<u_{i,\max},\qquad i=1,\dots,m,
\end{equation*}
while the strictly negative case is obtained analogously by a
global sign change.
For $T>0$, a trajectory $x:[0,T]\to D$ is called
\emph{admissible} if it is absolutely continuous and there exists
$u\in L^\infty(0,T;\mathbb{R}^m)$ such that
\eqref{eq:system} holds almost everywhere and
\[
    u(t)\in\Omega
    \qquad\text{for a.e. }t\in[0,T].
\]
The remainder of this section recalls, in condensed form, the setting and
local obstruction of \cite{bouazza2026small,bouazza2026feasible} that the present results build on.
Following \cite{bouazza2026small,bouazza2026feasible}, define
the instantaneous feasible-velocity set
\begin{equation*}
\label{eq:velocity-set}
    \mathcal V(x)
    :=
    \{F(x,u):u\in\Omega\}.
\end{equation*}
Since $\Omega$ is nonempty, compact, and convex, and
$F(x,\cdot)$ is affine, $\mathcal V(x)$ is a nonempty compact
convex subset of $\mathbb{R}^n$.

Let $\bar x\in D$ be a reference state, not necessarily an
admissible controlled equilibrium, such that $0\notin\mathcal V(\bar x)$.
We write $B_\rho(\bar x):=\{x\in\mathbb R^n:\|x-\bar x\|\le\rho\}$ for the
closed ball, which is compact, so the maxima in \eqref{eq:time-defs}
below are attained.
The local separation result established in
\cite{bouazza2026small,bouazza2026feasible} then provides a unit
covector $\lambda\in\mathbb{R}^n$, a radius $\rho>0$, and a
constant $\alpha>0$ such that $ B_\rho(\bar x)\subset D$
and
\begin{equation}
\label{eq:barrier}
    \lambda^\top F(x,u)\geq\alpha,
    \qquad
    \forall x\in B_\rho(\bar x),\
    \forall u\in\Omega.
\end{equation}
The corresponding shifted separating functional is
\begin{equation*}
\label{eq:barrier-functional}
    \Phi_\lambda(x)
    :=
    \lambda^\top(x-\bar x).
\end{equation*}
Hence every admissible trajectory remaining in
$B_\rho(\bar x)$ satisfies
\begin{equation}
\label{eq:barrier-growth}
    \dot\Phi_\lambda(x(t))
    =
    \lambda^\top F(x(t),u(t))
    \geq\alpha
    \qquad\text{a.e.}
\end{equation}

We now introduce the forward and reverse motions considered in
the remainder of the paper.
\vspace{0.0em}
\begin{definition}
\label{def:exc}
Fix $x^\star\in B_\rho(\xb)\setminus\{\xb\}$.
An admissible trajectory $x_f:[0,T_f]\to D$ is a
\emph{local forward leg} if
\[
x_f(0)=\xb,\qquad x_f(T_f)=x^\star,\qquad
x_f([0,T_f])\subset B_\rho(\xb).
\tag{i}\label{def:fwd}
\]
An admissible trajectory $x_r:[0,T_r]\to D$ is a
\emph{reverse transfer} if
$x_r(0)=x^\star$ and $x_r(T_r)=\xb$; it is a
\emph{reverse excursion} if
$x_r([0,T_r])\not\subset B_\rho(\xb)$.
Their concatenation is called a \emph{return excursion}.
\end{definition}
\vspace{0.0em}

If $x^\star$ is reachable from $\bar x$ through a local forward
leg, then \eqref{eq:barrier} gives
\begin{equation}\label{eq:phistar}
\Phi_\lambda(x^\star)
=\int_0^{T_f}\lambda^\top F(x_f(t),u_f(t))\,dt
\ge \alpha T_f>0 .
\end{equation}
By the same monotonicity, a reverse transfer confined to
$B_\rho(\bar x)$ would satisfy
$\Phi_\lambda(\bar x)-\Phi_\lambda(x^\star)\ge\alpha T_r>0$,
which contradicts \eqref{eq:phistar} since
$\Phi_\lambda(\bar x)=0$. This is the confined-return obstruction
of \cite{bouazza2026feasible,bouazza2026small}: any admissible reverse transfer from
$x^\star$ to $\bar x$, if it exists, must leave
$B_\rho(\bar x)$. The present work characterizes what such a
transfer must accomplish outside this neighborhood.
\section{Necessary Conditions and Bounds for Reverse Transfers}
\label{sec:reversal}
Throughout this section, $x^\star\in B_\rho(\xb)\setminus\{\xb\}$ satisfies $\Phi_\lambda(x^\star)>0$.
By \eqref{eq:phistar}, this holds in particular when $x^\star$ is reached from $\xb$ by a local forward leg
(Definition~\ref{def:exc}\ref{def:fwd}), but no other property of the forward motion is used below.
Whenever it exists, $x_r:[0,T_r]\to D$ denotes an admissible reverse transfer from $x^\star$ to $\xb$,
with associated admissible control $u_r$.

For $ c_i(x):=\lambda^\top g_i(x),
    \; i=1,\ldots,m,$
define the minimum admissible barrier rate
\begin{equation}
\label{eq:h-lambda}
\begin{aligned}
    h_\lambda(x)&:=\min_{u\in\Omega}\lambda^\top F(x,u)\\
&=\lambda^\top f_0(x)+\sum_{i=1}^m
\begin{cases}
u_{i,\min}\,c_i(x), & c_i(x)\ge 0,\\[1mm]
u_{i,\max}\,c_i(x), & c_i(x)<0.
\end{cases}
\end{aligned}
\end{equation}
Since $\lambda^\top F(x,u)$ is affine in $u$ and
$\Omega$ is a box, the minimum in \eqref{eq:h-lambda} is
attained componentwise at the corresponding endpoints of
$\Omega$. By \eqref{eq:barrier}, $h_\lambda\ge\alpha>0$ on $B_\rho(\bar x)$.
Under the standing continuity assumptions, $h_\lambda$ is continuous
on $D$.
Define the \emph{barrier-reversal region}
\begin{equation}
\label{eq:dminus}
    D_\lambda^-
    :=
    \{x\in D:h_\lambda(x)<0\}.
\end{equation}
At every state in $D_\lambda^-$, at least one admissible control
produces a strictly negative rate of $\Phi_\lambda$.
We first show that every admissible reverse transfer from the
previously reached state $x^\star$ back to $\bar x$ must necessarily
visit this reversal region.
\vspace{0.0em}
\begin{proposition}[Necessary barrier reversal]
\label{prop:barrier-reversal}
For every admissible reverse transfer, the set
\begin{equation}
\label{eq:Iminus}
     I_-
    :=
    \left\{
    t\in[0,T_r]:
    \lambda^\top F(x_r(t),u_r(t))<0
    \right\}
\end{equation}
has positive Lebesgue measure, and $x_r(t)\in D^-_\lambda$ for all
$t\in I_-$. Consequently, if $K\subset D$ contains the reverse
trajectory and $h_\lambda\ge0$ on $K$, then no such reverse transfer
can exist entirely in $K$.
\end{proposition}
\vspace{0.0em}
\begin{proof}
Since the reverse trajectory starts from $x^\star$ and ends at
$\bar x$,
\begin{align}
\int_0^{T_r}
\lambda^\top F(x_r(t),u_r(t))\,dt
=
\Phi_\lambda(\bar x)-\Phi_\lambda(x^\star)
=
-\Phi_\lambda(x^\star)
<0.
\label{eq:reverse-integral}
\end{align}
so the integrand is negative on a set of positive measure, on which
$h_\lambda(x_r)\le\lambda^\top F(x_r,u_r)<0$. If $h_\lambda\ge0$ on $K$, the integrand is nonnegative,
contradicting \eqref{eq:reverse-integral}.
\end{proof}
\vspace{0.0em}

Visiting $D^-_\lambda$ does not by itself guarantee that $\bar x$ is
reached. The next condition constrains instead the average velocity
required for the endpoint displacement.
\vspace{0.0em}
\begin{proposition}[Average-velocity feasibility]
\label{prop:average-velocity}
Let $K\subset D$ be compact and suppose that the reverse
transfer is contained in $K$, i.e., $x_r([0,T_r])\subset K.$
Define $ C_K:=\overline{\operatorname{co}}\Bigl(\bigcup_{x\in K}\mathcal V(x)\Bigr)$.
Then necessarily
\begin{equation}
\label{eq:average-velocity}
    \frac{\bar x-x^\star}{T_r}
    \in C_K.
\end{equation}
\end{proposition}
\vspace{0.0em}
\begin{proof}
By \eqref{eq:system}, $\xb-x^\star=\int_0^{T_r}F(x_r(t),u_r(t))\,dt$, and $F(x_r(t),u_r(t))\in\bigcup_{x\in K}V(x)$ for a.e.\ $t$,
so the time average $(\xb-x^\star)/T_r$ lies in $C_K$.
\end{proof}
\vspace{0.0em}
For a unit covector $\mu\in\mathbb{R}^n$, let $h_\mu(x):=\min_{u\in\Omega}\mu^\top F(x,u)$, as in \eqref{eq:h-lambda}, and
$\cone C_K:=\{s\,c:\ s\ge 0,\ c\in C_K\}$.
\vspace{0.0em}
\begin{corollary}[Time-free form and covector certificates]
\label{cor:time_free}
Under the setting of Proposition~\ref{prop:average-velocity}:
\begin{enumerate}[label=(\roman*),ref=(\roman*),leftmargin=*,nosep]
\item\label{cor:1}
a reverse transfer contained in $K$ exists only if ${\xb-x^\star\in\cone C_K}$;
\item \label{cor:2} 
if some unit covector $\mu$ satisfies $h_\mu\ge 0$ on $K$ and $\mu^\top(\xb-x^\star)<0$, then no
  reverse transfer from $x^\star$ to $\xb$ is contained in $K$;
\item \label{cor:3}
if $0\notin C_K$, the converse of \ref{cor:2} holds: $\xb-x^\star\notin\cone C_K$ if and only if such a
  covector $\mu$ exists.
\end{enumerate}
\end{corollary}
\vspace{0.0em}
\begin{proof}
\ref{cor:1} follows from \eqref{eq:average-velocity} with $s=T_r$. \ref{cor:2} A linear functional attains the same minimum over $C_K$ as over
$\bigcup_{x\in K}V(x)$, so $\min_{c\in C_K}\mu^\top c=\min_{x\in K}h_\mu(x)\ge 0$. If ${\xb-x^\star=T_r c}$ with
$c\in C_K$, then $\mu^\top(\xb-x^\star)\ge 0$, a contradiction. \ref{cor:3} If $0\notin C_K$, then $\cone C_K$ is a
closed convex cone, since $C_K$ is compact and convex. A point outside it is strictly separated from it by
some unit $\mu$ with $\mu^\top(\xb-x^\star)<0\le\mu^\top y$ for all $y\in\cone C_K$, i.e., $h_\mu\ge 0$ on $K$.
\end{proof}
\vspace{0.0em}
The last statement of Proposition~\ref{prop:barrier-reversal} is the special case $\mu=\lambda$ of Corollary~\ref{cor:time_free}\ref{cor:2}, in which $\lambda^\top(\xb-x^\star)
=-\Phi_\lambda(x^\star)<0$. Corollary~\ref{cor:time_free} does not require $\mu$ to satisfy the local separation \eqref{eq:barrier}, and
\ref{cor:3} shows that Proposition~\ref{prop:average-velocity} captures exactly the obstructions certified by all covectors simultaneously.
Condition \eqref{eq:average-velocity} does not, however, quantify how long the reverse transfer
must take. The next result gives a lower bound on $T_r$.
\vspace{0.0em}
\begin{proposition}[Reverse-transfer time budget]
\label{prop:time}
Under the setting of Proposition~\ref{prop:average-velocity},
assume in addition that $\Bc\rho(\bar x)\subset K$, and define
\begin{subequations}
\label{eq:time-defs}
\begin{alignat}{2}
r_\star &:= \|x^\star-\bar x\|,
&\quad
L_\rho &:= \max\nolimits_{\Bc\rho(\bar x)\times\Omega}\|F\|,
\label{eq:rstar}\\
L_K &:= \max\nolimits_{K\times\Omega}\|F\|,
&\quad
\beta_K &:= \max\nolimits_{K\times\Omega}\bigl[-\lambda^\top F\bigr]_+,
\label{eq:LK}\\
K^- &:= K\cap\{h_\lambda\le0\},
&\quad
d^- &:= \operatorname{dist}\bigl(\Bc\rho(\bar x),K^-\bigr),
\label{eq:closed-reversal}
\end{alignat}
\end{subequations}
where $[s]_+:=\max\{s,0\}$ and $L_\rho,L_K>0$.
If $\beta_K=0$, no admissible reverse transfer from $x^\star$
to $\bar x$ can remain in $K$. If $\beta_K>0$, then $d^->0$ and
every such reverse transfer satisfies
\begin{equation}
\label{eq:refined-time}
T_r \geq
\frac{2\rho-r_\star}{L_\rho}
\Bigl(1+\frac{\alpha}{\beta_K}\Bigr)
+\frac{\Phi_\lambda(x^\star)}{\beta_K}
+\frac{2d^-}{L_K}.
\end{equation}
\end{proposition}
\vspace{0.0em}
\begin{proof}
By the local obstruction established in
Section~\ref{sec:problem}, there exists
$\tau\in(0,T_r)$ such that
$x_r(\tau)\notin B_\rho(\xb)$. Define
\begin{align*}
t_{\rm out}
&:=
\sup\bigl\{
t\in[0,T_r]:
x_r([0,t])\subset B_\rho(\xb)
\bigr\},\\
t_{\rm in}
&:=
\inf\bigl\{
t\in[0,T_r]:
x_r([t,T_r])\subset B_\rho(\xb)
\bigr\}.
\end{align*}
Since $B_\rho(\xb)$ is closed and $x_r$ is continuous,
$x_r([0,t_{\rm out}])$ and
$x_r([t_{\rm in},T_r])$ are contained in
$B_\rho(\xb)$. Hence
\[
t_{\rm out}<\tau<t_{\rm in}.
\]
By maximality of $t_{\rm out}$ and minimality of $t_{\rm in}$,
\[
x_r(t_{\rm out}),\,x_r(t_{\rm in})
\in\partial B_\rho(\xb).
\]
On $[0,t_{\rm out}]$, the trajectory remains in
$B_\rho(\xb)$, so the definition of $L_\rho$ gives
\[
\rho-r_\star
\le
\|x_r(t_{\rm out})-x^\star\|
\le
\int_0^{t_{\rm out}}\|\dot x_r(t)\|\,dt
\le
L_\rho t_{\rm out}.
\]
Similarly,
\[
\rho
=
\|x_r(t_{\rm in})-\xb\|
\le
\int_{t_{\rm in}}^{T_r}\|\dot x_r(t)\|\,dt
\le
L_\rho(T_r-t_{\rm in}).
\]
Therefore, with
\[
I_\rho
:=
\{t\in[0,T_r]:
x_r(t)\in B_\rho(\xb)\},
\]
we have
\begin{equation}
\label{eq:Irho-bound}
|I_\rho|
\ge
t_{\rm out}+T_r-t_{\rm in}
\ge
\frac{2\rho-r_\star}{L_\rho}.
\end{equation}

By Proposition~\ref{prop:barrier-reversal}, the set $I_-$
defined in~\eqref{eq:Iminus} has positive measure. Moreover,
\[
I_\rho\cap I_-=\varnothing,
\]
because
$\lambda^\top F(x,u)\ge\alpha>0$ on
$B_\rho(\xb)\times\Omega$.

Along the reverse transfer, which is contained in $K$, the
barrier rate is at least $\alpha$ on $I_\rho$, at least
$-\beta_K$ on $I_-$, and nonnegative outside
$I_\rho\cup I_-$. Using
\[
\int_0^{T_r}
\lambda^\top F(x_r(t),u_r(t))\,dt
=
\Phi_\lambda(\xb)-\Phi_\lambda(x^\star)
=
-\Phi_\lambda(x^\star),
\]
we obtain
\[
-\Phi_\lambda(x^\star)
\ge
\alpha|I_\rho|
-
\beta_K|I_-|.
\]
If $\beta_K=0$, the right-hand side is strictly positive,
whereas the left-hand side is negative because
$\Phi_\lambda(x^\star)>0$. This is impossible, so no such
reverse transfer can remain in $K$.

Assume henceforth that $\beta_K>0$. Rearranging the preceding
inequality gives
\begin{equation}
\label{eq:Iminus-bound}
|I_-|
\ge
\frac{
\alpha|I_\rho|+\Phi_\lambda(x^\star)
}{
\beta_K
}.
\end{equation}

Since $\beta_K>0$, there exists
$(x,u)\in K\times\Omega$ such that
$\lambda^\top F(x,u)<0$. Hence
\[
h_\lambda(x)
\le
\lambda^\top F(x,u)
<0,
\]
so
\[
K^-:=K\cap\{h_\lambda\le0\}
\]
is nonempty. Since $h_\lambda$ is continuous and $K$ is
compact, $K^-$ is compact. Moreover,
$h_\lambda\ge\alpha>0$ on $B_\rho(\xb)$, so
\[
K^-\cap B_\rho(\xb)=\varnothing.
\]
Because both sets are compact,
\[
d^-:=
\operatorname{dist}\bigl(B_\rho(\xb),K^-\bigr)>0.
\]

Now define
\[
I_R
:=
\{t\in[0,T_r]:
x_r(t)\in K^-\}.
\]
For every $t\in I_-$,
\[
h_\lambda(x_r(t))
\le
\lambda^\top F(x_r(t),u_r(t))
<0,
\]
hence $I_-\subset I_R$. Thus $I_R$ is nonempty. Since
$x_r$ is continuous and $K^-$ is closed, $I_R$ is closed in
$[0,T_r]$. Therefore,
\[
t_1:=\min I_R,
\qquad
t_2:=\max I_R
\]
are well defined.

Since
$x_r(0)=x^\star\in B_\rho(\xb)$ and
$x_r(T_r)=\xb\in B_\rho(\xb)$, while
$K^-\cap B_\rho(\xb)=\varnothing$, one has
$0<t_1\le t_2<T_r$. Define
\[
s_1
:=
\max\bigl\{
t\in[0,t_1]:
x_r(t)\in B_\rho(\xb)
\bigr\},
\]
and
\[
s_2
:=
\min\bigl\{
t\in[t_2,T_r]:
x_r(t)\in B_\rho(\xb)
\bigr\}.
\]
These extrema exist because the corresponding sets are
nonempty and closed.

By the definition of $d^-$,
\[
\|x_r(t_1)-x_r(s_1)\|
\ge d^-,
\qquad
\|x_r(s_2)-x_r(t_2)\|
\ge d^-.
\]
Since the reverse trajectory is contained in $K$ and
$\|\dot x_r(t)\|\le L_K$ almost everywhere,
\[
d^-
\le
\int_{s_1}^{t_1}\|\dot x_r(t)\|\,dt
\le
L_K(t_1-s_1),
\]
and similarly
\[
d^-
\le
\int_{t_2}^{s_2}\|\dot x_r(t)\|\,dt
\le
L_K(s_2-t_2).
\]
Consequently,
\[
t_1-s_1\ge\frac{d^-}{L_K},
\qquad
s_2-t_2\ge\frac{d^-}{L_K}.
\]

By maximality of $s_1$ and minimality of $t_1$, the trajectory
lies outside both $B_\rho(\xb)$ and $K^-$ on $(s_1,t_1)$.
Likewise, it lies outside both sets on $(t_2,s_2)$. Hence these
two transit intervals are disjoint from $I_\rho$ and, since
$I_-\subset I_R$, also from $I_-$. They are mutually disjoint
as well. Therefore,
\[
T_r
\ge
|I_\rho|
+
|I_-|
+
(t_1-s_1)
+
(s_2-t_2),
\]
and thus
\[
T_r
\ge
|I_\rho|
+
|I_-|
+
\frac{2d^-}{L_K}.
\]
Using~\eqref{eq:Iminus-bound}, we obtain
\[
T_r
\ge
\left(
1+\frac{\alpha}{\beta_K}
\right)|I_\rho|
+
\frac{\Phi_\lambda(x^\star)}{\beta_K}
+
\frac{2d^-}{L_K}.
\]
Finally, substituting~\eqref{eq:Irho-bound} yields
\[
T_r
\ge
\frac{2\rho-r_\star}{L_\rho}
\left(
1+\frac{\alpha}{\beta_K}
\right)
+
\frac{\Phi_\lambda(x^\star)}{\beta_K}
+
\frac{2d^-}{L_K},
\]
which is precisely~\eqref{eq:refined-time}.
\end{proof}
\vspace{0.0em}

The three terms of \eqref{eq:refined-time} account, respectively,
for the time spent inside $B_\rho(\bar x)$, for the
negative barrier motion needed to compensate the accumulated
level $\Phi_\lambda(x^\star)$ and the increase $\alpha|I_\rho|$,
and for the transit to and from $K^-$.

For any admissible $(\lambda,\rho)$ satisfying
\eqref{eq:barrier}, \eqref{eq:refined-time} provides a valid
lower bound with
$\alpha=\min_{B_\rho(\xb)}h_\lambda$; the bound may therefore
be optimized over such choices.
\begin{remark}[Excursion radius]
\label{rmk:excursion-radius}
Proposition~\ref{prop:barrier-reversal} implies that every
reverse transfer contained in $K$ visits $K^-$, hence
\begin{equation}
\label{eq:excursion-radius}
\max_{t\in[0,T_r]}\|x_r(t)-\xb\|
\ge
\dist(\xb,K^-)
=
\rho+d^- .
\end{equation}
More generally, for any unit covector $\mu$ satisfying
${\mu^\top(\xb-x^\star)<0}$, the same argument yields
$$\max_{t\in[0,T_r]}\|x_r(t)-\bar x\|\ \ge\ \dist\bigl(\bar x,\,K\cap\{h_\mu\le 0\}\bigr),$$
so the bound may be maximized over such $\mu$.
\end{remark}
 \section{Applications and Illustration}
\label{sec:validation}
\begin{table}[!t]
\caption{Quantities of Proposition~\ref{prop:time} ($\lambda=(0,1)^\top$ resp.\ $e_{v_\eta}$). Lengths in normalized units.}
\label{tab:validation}
\centering
\setlength{\tabcolsep}{2.6pt}
\begin{tabular}{lrrr@{\hspace{6pt}}lrrr}
\hline
 & Osc. & Cubic & Cable &  & Osc. & Cubic & Cable \\
\hline
$\rho$                  & 0.3500 & 0.5000 & 0.1500 & $L_\rho$     & 5.638  & 5.987  & 4.578  \\
$r_\star$               & 0.2678 & 0.3414 & 0.1402 & $L_K$        & 18.76  & 23.32  & 5.609  \\
$\Phi_\lambda(z^\star)$ & 0.2661 & 0.3381 & 0.1364 & $T_f$        & 0.1000 & 0.1000 & 0.1500 \\
$R_K$                   & 1.0977 & 1.8449 & 0.6522 & $T_{\rm lb}$ & 0.1215 & 0.1938 & 0.1593 \\
$d^-$                   & 0.1500 & 0.5000 & 0.0739 & $T_r$        & 1.3343 & 1.3454 & 1.8054 \\
$\alpha$                & 1.070  & 2.465  & 0.1764 & $R_{\rm lb}$ & 0.5000 & 1.0000 & 0.2239 \\
$\beta_K$               & 12.05  & 14.87  & 1.454  &              &        &        &        \\
\hline
\end{tabular}
\end{table}

 \begin{table}[!t]
\caption{Minimum-time returns versus the bounds.
$R_{\min}:=\max_t\|z_{\min}(t)-\bar z\|$ and
$T_{\rm nv}:=(2R_{\rm lb}-r_\star)/L_{R_{\min}}$. Times in s.}
\label{tab:mintime}
\centering
\setlength{\tabcolsep}{6pt}
\begin{tabular}{lccc}
\hline
 & Osc.\ ($\gamma=4$) & Cubic & Cable$^\dagger$ \\
\hline
$T_r$                   & 1.334        & 1.345       & 1.805        \\
$T_{\min}$              & 1.103        & 1.120       & 1.263        \\
$t_1,\ t_2$             & 0.327, 0.722 & 0.355, 0.71 & 0.158, 1.076 \\
$R_{\min}$              & 1.507        & 2.331       & 0.900        \\
\hline
$T_{\rm lb}$            & 0.095        & 0.153       & 0.114        \\
$T_{\rm nv}$            & 0.019        & 0.040       & 0.051        \\
$T_{\min}/T_{\rm lb}$   & 11.6         & 7.3         & 11.1         \\
$T_{\rm lb}/T_{\rm nv}$ & 5.0          & 3.8         & 2.2          \\
\hline
\end{tabular}
\end{table}
In the first two examples, the normalized model $\dot z=F_z(z,\cdot)$ is
again of the form~\eqref{eq:system} with a zero-excluding input box, so
the results of Section~\ref{sec:reversal} apply directly in the
coordinates $z$. The existence of an exact return is established
analytically in both, and numerical computations serve only to evaluate
the bounds.

\subsection{Positive-input nonlinear oscillator}
\label{sec:osc}
\begin{figure*}[!t]
\centering
\includegraphics[width=\textwidth]{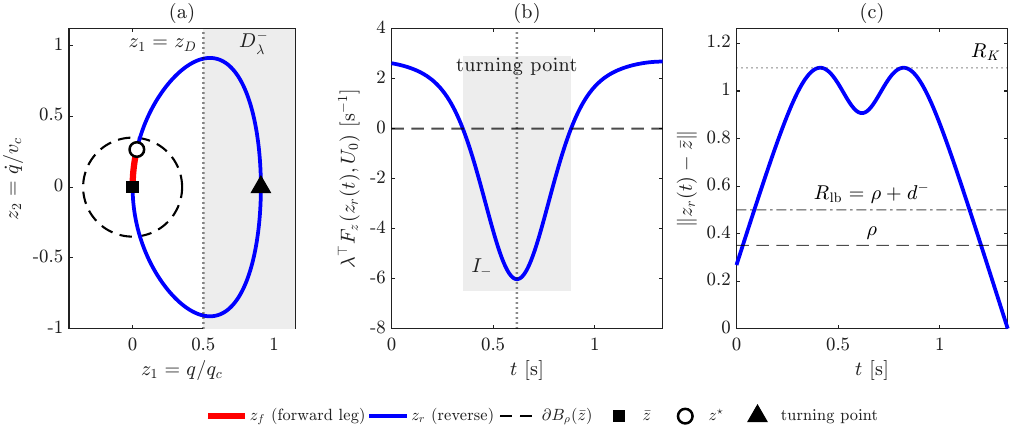}
\caption{Positive-input oscillator ($\gamma=4$).
(a) Exact excursion through $z^\star$ and the turning point.
(b) Barrier rate along $z_r$.
(c) Excursion radius and lower bound $R_{\rm lb}$.}
\label{fig:osc}
\end{figure*}

Consider the undamped Duffing-type oscillator with hardening cubic
stiffness \cite{nayfeh1979nonlinear}
\begin{equation}
    m\ddot q+kq+k_3q^3=u,
    \quad
    u\in[\umin,\umax],
    \,
    0<\umin<\umax,
    \label{eq:duffing}
\end{equation}
with $m,k,k_3>0$, here subject to a strictly positive input
constraint. With $x=(q,\dot q)^\top$, \eqref{eq:duffing} takes the
form \eqref{eq:system} with
\begin{equation}
    f_0(x)=\big(x_2,\,-(kx_1+k_3x_1^3)/m\big)^\top,
    \,
    g_1(x)=(0,\,1/m)^\top.
    \label{eq:duffing_ss}
\end{equation}
At $\bar x=0$,
$\mathcal V(\bar x)=\{(0,u/m)^\top:u\in[\umin,\umax]\}$,
so $0\notin\mathcal V(\bar x)$. Choosing $\lambda=(0,1)^\top$ gives
$\Phi_{\lambda}(x)=x_2=\dot q$ and
\begin{equation}
h_{\lambda}(x)=\tfrac{1}{m}\bigl(\umin-kx_1-k_3x_1^3\bigr),
\end{equation}
so that $D^-_{\lambda}=\{x:kx_1+k_3x_1^3>\umin\}$. Sufficiently far
from $\bar x$, the restoring force can dominate the smallest admissible
input and make the separating functional decrease.
\vspace{0.0em}
\paragraph{Exact return construction}
Fix a constant control $u(t)\equiv u_0$ with $\umin<u_0<\umax$. The
resulting dynamics is conservative, with energy 
\begin{equation}
    E(q,\dot q)
    =
    \tfrac12m\dot q^2+\tfrac12kq^2+\tfrac14k_3q^4-u_0q.
    \label{eq:energy}
\end{equation}
Starting from $(q,\dot q)=(0,0)$ gives $E\equiv0$, hence
\[
\dot q^2=\tfrac{2}{m}W(q),\qquad
W(q):=q\bigl(u_0-\tfrac12kq-\tfrac14k_3q^3\bigr).
\]
The bracket is strictly decreasing for $q>0$, so $W>0$ on
$(0,q_{\max})$, where $q_{\max}>0$ is the unique root of
$$\tfrac12kq+\tfrac14k_3q^3=u_0.$$ Since
$W'(q_{\max})=-\tfrac12kq_{\max}-\tfrac34k_3q_{\max}^3<0$, this root is
simple, and the turning point is reached in the finite time

\begin{equation}
    T_{\rm turn}
    =
    \sqrt{\tfrac{m}{2}}
    \int_0^{q_{\max}}
    \frac{dq}{\sqrt{W(q)}}
    <\infty,
    \label{eq:Tturn}
\end{equation}
where $\ddot q(T_{\rm turn})<0$, so the motion reverses. Since the
equation contains no velocity-dependent term, time reversibility
and uniqueness give $q(T_{\rm turn}+s)=q(T_{\rm turn}-s)$, so the
trajectory returns exactly to $\bar x$ at
$T_{\rm return}=2T_{\rm turn}$.

This exact return is used only as a benchmark for the bounds of
Section~\ref{sec:reversal}: its existence already follows from
classical recurrence results
\cite{lobry1974controllability,bonnard1981controlabilite,
jurdjevic1997geometric}, since the constant-control field is
conservative with proper energy and the Lie algebra rank condition
holds.
\vspace{0.0em}
\paragraph{Normalized illustration} \label{par:osc-norm}
Introduce the scales 
${q_c=\umin/k}$ $ \omega_0=\sqrt{k/m}\quad \text{and}\quad
v_c=\omega_0q_c$
and the normalized variables
${z_1=q/q_c,\quad z_2=\dot q/v_c,}$ ${ U=u/\umin\in[1,U_{\max}],}$
with $U_{\max}:=\umax/\umin$ and the dimensionless stiffness
${\gamma:=k_3q_c^3/\umin=k_3\umin^2/k^3}$. The normalized dynamics is
\begin{equation}
    \dot z=F_z(z,U)=\omega_0\big(z_2,\;U-z_1-\gamma z_1^3\big)^\top,
    \label{eq:osc_norm}
\end{equation}
with $\bar z=0$ and the same covector $\lambda=(0,1)^\top$ in normalized
coordinates, so that ${h_{\lambda}(z)=\omega_0(1-z_1-\gamma z_1^3),}$ ${
D^-_{\lambda}=\{z:z_1+\gamma z_1^3>1\},}$
whose boundary $z_1=z_D$ solves ${z_D+\gamma z_D^3=1}$. Along the
zero-energy orbit, with $U_0=u_0/\umin$ and $z_{\max}:=q_{\max}/q_c$,
\[
z_2^2=2U_0z_1-z_1^2-\tfrac{\gamma}{2}z_1^4,
\qquad\text{hence}\qquad
\|z\|^2=2U_0z_1-\tfrac{\gamma}{2}z_1^4 .
\]
Maximizing over $z_1\in[0,z_{\max}]$ shows that the complete trajectory
is contained a priori in $K=B_{R_K}(0)$, where
\[
R_K^2=2U_0\widetilde z-\tfrac{\gamma}{2}\widetilde z^{\,4},\qquad
\widetilde z:=\min\{(U_0/\gamma)^{1/3},z_{\max}\},
\]
with $\widetilde z=z_{\max}$ for $\gamma=0$.

For the numerical illustration we take ${m=1~\mathrm{kg},\quad k=5~\mathrm{N/m}, \quad
k_3=500~\mathrm{N/m^3}, \quad \umin=1~\mathrm{N},}$ 
$ { \umax=2~\mathrm{N }\quad \text{and} \quad u_0=1.2~\mathrm{N}.}$ Then $q_c=0.2~\mathrm{m}, \quad$ $ \omega_0=2.236~\mathrm{s^{-1}},$  ${ \quad U_0=1.2, \quad U_{\max}=2 }$
 ${\quad \text{and} \quad \gamma=4,}$
 which give $z_D=0.5$, $z_{\max}=0.9071$ and $R_K=1.0977$.

We choose $\rho=0.35<z_D$ and $T_f=0.1$~s. The forward leg ends at
${z^\star=(0.0299,\,0.2661)^\top}$, with
${r_\star=\|z^\star\|=0.2678<\rho}$, and the derivative of $\|z\|^2$
along the motion, ${2\omega_0z_2(U_0-\gamma z_1^3)}$, is positive on
$[0,T_f]$, so the forward leg remains inside $B_\rho(\bar z)$. The
reverse trajectory is ${z_r(t):=z(T_f+t)}$, $t\in[0,T_r]$, with
$T_r=T_{\rm return}-T_f$.

The quantities of Proposition~\ref{prop:time} are evaluated as follows.
The constants $\alpha=\omega_0(1-\rho-\gamma\rho^3),$ ${\,
\beta_K=\omega_0(R_K+\gamma R_K^3-1),}$ $\, d^-=z_D-\rho$ are exact, and so are ${L_\rho=\omega_0(U_{\max}+\rho+\gamma\rho^3),}$ $ L_K=\omega_0(U_{\max}+R_K+\gamma R_K^3),$
since ${\|F_z\|^2/\omega_0^2=z_2^2+(U-z_1-\gamma z_1^3)^2
\le(U_{\max}+R+\gamma R^3)^2}$ on $B_R(0)$, with equality at $z=(-R,0)^\top$, $U=U_{\max}$.

Table~\ref{tab:validation} and Fig.~\ref{fig:osc} summarize the
illustration, where $T_{\rm lb}$ and $R_{\rm lb}:=\rho+d^-$ denote the
right-hand sides of \eqref{eq:refined-time} and
\eqref{eq:excursion-radius}, and
$R_{\rm obs}:=\max_{t\in[0,T_r]}\|z_r(t)-\bar z\|$ is the observed
excursion radius. Both bounds hold, with $T_r\approx 11T_{\rm lb}$ and
${R_{\rm obs}=R_K\approx 2.2R_{\rm lb}}$. The three terms of the time bound
contribute ${0.083+0.022+0.016}$~s, showing that most of the actual return
time is spent on the remote part of the orbit and is therefore not
captured by the uniform lower bound.

Varying $\gamma$ from $0$ to $10$ while keeping
$\rho=0.35$ shows the same trend: the reversal threshold
moves toward $\bar z$, while both the normalized return time
and its lower bound decrease. Specifically,
$(z_D,\omega_0T_r,\omega_0T_{\rm lb})$ changes from
$(1,6.06,0.755)$ at $\gamma=0$ to
$(0.393,2.54,0.199)$ at $\gamma=10$. Over this range,
$T_r/T_{\rm lb}$ increases from about $8$ to $13$, indicating
greater conservatism as the nonlinearity strengthens.
\vspace{0.0em}
\paragraph{A return absent from the linearization}
Set $k=0$ in \eqref{eq:duffing}, so that
$m\ddot q+k_3q^3=u$. Its linearization at $\bar x=0$ is the
double integrator $\ddot q=u/m$ with $u\ge u_{\min}>0$, for
which $\dot q(t)>0$ for every $t>0$ and no return is possible.
For the nonlinear system, $D_\lambda^-=\{q>(u_{\min}/k_3)^{1/3}\},$
and the constant-control construction above applies with
${W(q)=u_0q-\frac14k_3q^4}$. Thus
${q_{\max}=(4u_0/k_3)^{1/3}}$ and an exact finite-time return
exists. With the parameters of Section~\ref{par:osc-norm}, $q_D=0.126$\,m and $T_{\rm return}=1.445$\,s.
Normalizing with $q_D$ and $\omega:=(u_{\min}/(mq_D))^{1/2}=2.817$\,s$^{-1}$ gives
${\dot z=\omega(z_2,U-z_1^3)^\top}$ and $D_\lambda^-=\{z_1>1\}$; with $\rho=0.5$ and
$T_f=0.1$\,s, Table~I gives $T_r\simeq 6.9\,T_{\rm lb}$.
\subsection{Cable-suspended mass with minimum tension}
\label{sec:cable}
\begin{figure*}[!t]
\centering
\includegraphics[width=\textwidth]{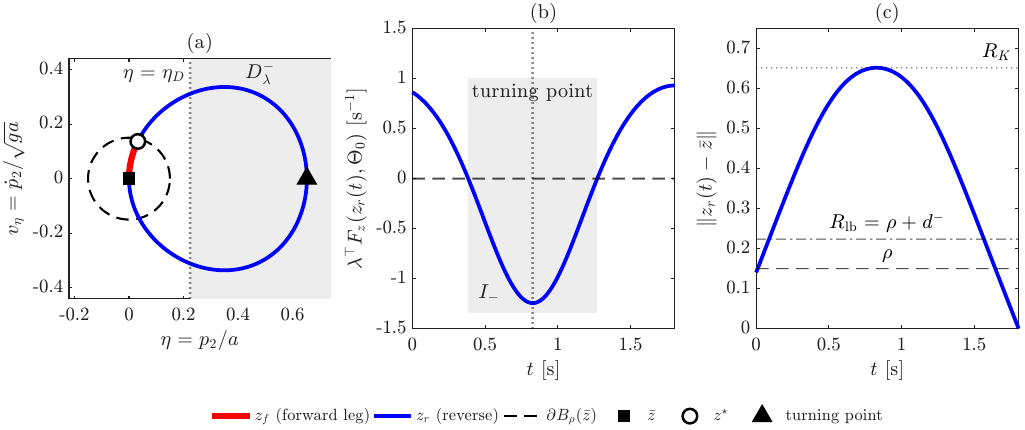}
\caption{Cable-suspended mass.
(a) Exact excursion in the $(\eta,v_\eta)$ plane.
(b) Barrier rate along $z_r$.
(c) Excursion radius and lower bound $R_{\rm lb}$.}
\label{fig:cable}
\end{figure*}
As in the planar cable-suspended parallel robot of
\cite{gosselin2012dynamic,gosselin2014dynamic}, consider a point mass
$m$ moving in the vertical plane, suspended by two cables attached at
$A_1=(-a,H)$ and ${A_2=(a,H)}$, with tensions $\tau_i\in[\tmin,\tmax]$,
$0<\tmin<\tmax$; the strictly positive lower bound keeps the cables
taut \cite{pott2018cable}. With $p=(p_1,p_2)$ and
$e_i(p):=(A_i-p)/\|A_i-p\|$, the dynamics is
\begin{equation}
\label{eq:cable}
m\ddot p=\tau_1e_1(p)+\tau_2e_2(p)-mg\,(0,1)^\top.
\end{equation}
Define the dimensionless state $z=(\xi,\eta,v_\xi,v_\eta)^\top$ by
${(\xi,\eta)=p/a}$ and $(v_\xi,v_\eta)=\dot p/\sqrt{ga}$, and the
dimensionless tensions $\Theta_i:=\tau_i/mg\in[\Tmin,\Tmax]$, with
$\Tmin:=\tmin/mg$ and $\Tmax:=\tmax/mg$. Since $e_i$ is invariant under
scaling, we write $e_i(\xi,\eta)=(e_{i\xi},e_{i\eta})^\top$, with
normalized anchors ${\bar A_i=(\mp1,H/a)}$. Keeping physical time and
setting ${\omega_c:=\sqrt{g/a}}$, the dynamics \eqref{eq:cable} becomes
$\dot z=F_z(z,\Theta)$ on $D:=\{\eta<H/a\}$, where
\begin{equation}
\label{eq:cable_ss}
    F_z(z,\Theta)
    :=
    \omega_c\big(
      v_\xi,\;v_\eta,\;
      \sum\nolimits_i\Theta_ie_{i\xi},\;
      \sum\nolimits_i\Theta_ie_{i\eta}-1
    \big)^{\!\top}.
\end{equation}

Consider the rest state $\bar z=0$ below the midpoint of the anchors,
and let $H=a$. At $\bar z$, $e_{1\eta}=e_{2\eta}=1/\sqrt2$, so the
vertical component of every admissible velocity is
$$\omega_c\big((\Theta_1+\Theta_2)/\sqrt2-1\big)\ge
\omega_c(\sqrt2\,\Tmin-1).$$ Hence
\begin{equation}
\label{eq:cannot_hover}
    0\notin\mathcal V(\bar z)
    \quad\text{whenever}\quad
    \sqrt2\,\Tmin>1,
\end{equation}
i.e., $2\tmin\cos(\pi/4)>mg$. The mass cannot hover when the smallest
admissible tensions already generate a vertical force larger than its
weight.

Choose $\lambda=(0,0,0,1)^\top$, so that
$\Phi_\lambda(z)=v_\eta$ and
\begin{equation}
\label{eq:cable_Dminus}
    h_\lambda(z)
    =
    \omega_c\big[
        \Tmin \big(e_{1\eta}(\xi,\eta)+e_{2\eta}(\xi,\eta)\big)-1
    \big].
\end{equation}
The reversal region $D_\lambda^-$ thus depends only on the cable
geometry. The barrier can decrease once the cables are flat enough for
gravity to dominate the smallest admissible tensions. On the symmetry
axis $\xi=0$, one has
$$e_{1\eta}=e_{2\eta}=s(\eta):=(1-\eta)/\sqrt{1+(1-\eta)^2},$$ so
$D_\lambda^-\cap\{\xi=0\}=\{\eta>\eta_D\}$, where $\eta_D$ is the
unique solution of $2\Tmin\,s(\eta_D)=1$.
\vspace{0.0em}
\paragraph{Exact return construction}
Apply the constant symmetric tensions
$\Theta_1=\Theta_2=\Theta_0\in(\Tmin,\Tmax)$. By symmetry and
uniqueness, a trajectory starting from $\bar z$ satisfies $\xi\equiv0$
and $v_\xi\equiv0$, and the vertical dynamics reduces to
\begin{equation}
\label{eq:cable_vertical}
    \dot\eta=\omega_cv_\eta,
    \qquad
    \dot v_\eta=\omega_c\big(2\Theta_0s(\eta)-1\big).
\end{equation}
With the effective potential
\begin{equation}
\label{eq:cable_pot}
    P(\eta):=\eta+2\Theta_0\sqrt{1+(1-\eta)^2},
\end{equation}
one has
\[
P'(\eta)=1-2\Theta_0s(\eta),\qquad
P''(\eta)=\frac{2\Theta_0}{(1+(1-\eta)^2)^{3/2}}>0,
\]
so $E_c:=\tfrac12v_\eta^2+P(\eta)$ is conserved and equals $P(0)$ along
the motion from $\bar z$. Since $P'(0)=1-\sqrt2\,\Theta_0<0$ whenever
${\Theta_0>1/\sqrt2}$, and $P(1)-P(0)=1-2(\sqrt2-1)\Theta_0$, the
condition
\begin{equation}
\label{eq:Theta0-range}
    \frac{1}{\sqrt2}<\Theta_0<\frac{1}{2(\sqrt2-1)}
\end{equation}
and the strict convexity of $P$ give a unique $\eta_{\rm turn}\in(0,1)$
with $P(\eta_{\rm turn})=P(0)$. Let $Q(\eta):=P(0)-P(\eta)$. Then $Q>0$
on $(0,\eta_{\rm turn})$, the zero at $\eta_{\rm turn}$ is simple since
$P'(\eta_{\rm turn})>0$, and $v_\eta=\sqrt{2Q(\eta)}$ along the outgoing
branch. By \eqref{eq:cable_vertical}, the physical turning time is
\begin{equation}
\label{eq:cable_Tturn}
    T_{\rm turn}
    =
    \sqrt{\tfrac{a}{2g}}
    \int_0^{\eta_{\rm turn}}
    \frac{d\eta}{\sqrt{Q(\eta)}}
    <\infty.
\end{equation}
At $\eta_{\rm turn}$, $v_\eta=0$ and $2\Theta_0s(\eta_{\rm turn})-1<0$,
so the vertical motion reverses. The dynamics being autonomous and
time-reversible, uniqueness implies an exact return to $\bar z$ at
${T_{\rm return}=2T_{\rm turn}}$. Thus the mass rises along the symmetry
axis, enters $D_\lambda^-$ once $\eta>\eta_D$, reaches the turning
point and returns exactly to the reference state, with both cable
tensions strictly positive. 

Along this trajectory, $\|z\|^2=\eta^2+2Q(\eta)$ and
\[
    \frac{d}{d\eta}\|z\|^2
    =
    2\eta-2P'(\eta)
    =
    2(1-\eta)\Big(\frac{2\Theta_0}{\sqrt{1+(1-\eta)^2}}-1\Big)>0
\]
for $0\le\eta<\eta_{\rm turn}$, since $\eta_{\rm turn}<1$ and
$\Theta_0>1/\sqrt2$. Hence the state norm is maximal at the turning
point, and $K=B_{R_K}(0)$ with $R_K=\eta_{\rm turn}$ contains the
complete return trajectory.
\paragraph{Parameters and illustration}
We take
$m=1~\mathrm{kg}, \quad a=H=1~\mathrm{m},\quad g=9.81~\mathrm{m/s^2},$ $\tmin=8~\mathrm{N},
$
$\tmax=16~\mathrm{N} \qquad \text{and} \qquad \tau_0=9~\mathrm{N},$
 ${\text{so that} \quad \Tmin=0.8155, \quad \Tmax=1.631, \quad 
\Theta_0=0.9174 }$
$\quad  \text{and} \quad \omega_c=3.132~\mathrm{s^{-1}}.$
Condition~\eqref{eq:cannot_hover} holds since
$$2\tmin\cos(\pi/4)=11.31~\mathrm{N} >mg=9.81~\mathrm{N},$$ and
condition~\eqref{eq:Theta0-range} holds since
${0.7071<\Theta_0=0.9174<1.2071.}$ The reversal threshold and turning
point are $\eta_D=0.2239$ and $ \eta_{\rm turn}=0.6522,$ so $ R_K=0.6522, $ and the exact-return time is $T_{\rm return}=1.955$~s.

We fix $\rho=0.15<\eta_D$ and $T_f=0.15$~s, which gives
${z^\star=(0,\,0.0324,\,0,\,0.1364)^\top}$ and
${r_\star=\|z^\star\|=0.1402<\rho}$. The state norm increases along this
forward leg, so $z_f$ satisfies
Definition~\ref{def:exc}\ref{def:fwd}. The reverse trajectory is
${z_r(t):=z(T_f+t)}$, ${t\in[0,T_r]}$, with
$T_r=T_{\rm return}-T_f$. 

The constants $\alpha,\beta_K,L_\rho,$ and $L_K$ are evaluated
from their definitions over the position disk and the vertices
of the tension box. A radial search with bisection locates the
nearest point of $K^-$ at $(0,\eta_D)$, yielding
$d^-=\eta_D-\rho$.

Table~\ref{tab:validation} and Fig.~\ref{fig:cable} summarize the
illustration. Both bounds hold, with $T_r\approx 11\,T_{\rm lb}$ and
$R_{\rm obs}=R_K\approx 2.9\,R_{\rm lb}$. The barrier-compensation term
$\Phi_\lambda(z^\star)/\beta_K=0.094$~s is the largest contribution to
$T_{\rm lb}$, because the most negative barrier rate available inside
$K$ remains small. The much larger actual return time is mainly
determined by the remote part of the nonlinear motion.

\emph{Minimum-time benchmark.}
Without a state constraint, the minimum-time return crosses
the anchor line and leaves $D$. With the workspace constraint
$\eta\le0.9$, the optimal tensions are symmetric and
bang--bang, with $T_{\min}=1.263$\,s, against
$T_r=1.805$\,s for the constant-tension return. For
$K=B_{0.901}(0)$, which contains this trajectory,
\eqref{eq:refined-time} gives $T_{\rm lb}=0.114$\,s, hence
$T_{\min}\simeq11.1T_{\rm lb}$.

The existence of this return is consistent with the recurrence
results
\cite{lobry1974controllability,bonnard1981controlabilite,
jurdjevic1997geometric}: the constant-tension dynamics is
Hamiltonian on the relevant compact energy sublevels and the
Lie algebra rank condition holds.

\subsection{Assessment of the bounds}

Optimizing \eqref{eq:refined-time} over admissible
$(\lambda,\rho)$ improves the values of Table~\ref{tab:validation} by less than
$9\%$. Minimum-time returns computed by direct multiple
shooting are reported in Table~\ref{tab:mintime}; they remain $7$--$12$
times longer than $T_{\rm lb}$, showing that the main
conservatism comes from the uniform extrema in
\eqref{eq:time-defs}. The proposed bound nevertheless exceeds
the naive distance-over-speed estimate by factors between
$2.2$ and $5$. For a priori balls $K=B_R(\bar z)$, no return
is possible before the corresponding reversal region is
reached; in the cable case, for example, confinement to
$R=0.25$ and $R=0.3$ gives $T_r\ge2.19$ s and
$T_r\ge0.77$ s, respectively.

\subsection{An impossibility case}
 A nonempty reversal region for the covector of Section~\ref{sec:problem} does not guarantee a return. Consider the chemostat
\cite{smith1995theory,harmand2017chemostat}, with biomass $X$,
substrate $S$ and dilution rate $\delta$ as input,
\[
\dot X=(\mu(S)-\delta)X,\qquad
\dot S=\delta(S_{\rm in}-S)-\mu(S)X/Y,
\]
$$ \text{with} \quad \delta\in[\delta_{\min},\delta_{\max}],\quad  \delta_{\min}>0,$$ and an
increasing uptake rate $\mu$ with $\mu(0)=0$ and
${\mu(S_{\rm in})>\delta_{\min}}$. The constraint $\delta_{\min}>0$ is
zero-excluding, since the reactor is always flushed. Put ${Z:=X/Y+S}$, so
that $\dot Z=\delta(S_{\rm in}-Z)$, and let
$$\Sigma:=\{X>0,\ S\ge 0,\ Z<S_{\rm in}\},$$ which is forward invariant.
Take a reference state ${\xb=(\bar X,\bar S)\in\Sigma}$ with $\bar X>0$ and $\mu(\bar S)<\delta_{\min}$.

\textbf{A reversal region exists.} The unit covector $\lambda=(-1,0)^\top$ gives
$h_\lambda(x)=(\delta_{\min}-\mu(S))X$, so $h_\lambda(\xb)>0$ because ${\bar X>0}$, and $0\notin V(\xb)$, i.e.,
biomass necessarily decreases near $\xb$. Its reversal region $D_\lambda^-=\{\mu(S)>\delta_{\min}\}$, where
biomass can grow again, meets $\Sigma$. Proposition~\ref{prop:barrier-reversal} with this $\lambda$ therefore does not exclude a return.

\textbf{No return exists.} Let $x^\star\in\Sigma\setminus\{\xb\}$ be reached from $\xb$ by any admissible
trajectory of positive duration, and suppose that a reverse transfer $x_r$ from $x^\star$ to $\xb$ exists.
Since $\Sigma$ is forward invariant, $K:=x_r([0,T_r])$ is a compact subset of $\Sigma$. The unit covector
$\tilde\mu:=(1/Y,1)^\top/\sqrt{1+Y^{-2}}$ satisfies $\tilde\mu^\top F(x,\delta)=\delta(S_{\rm in}-Z)/\sqrt{1+Y^{-2}}$,
hence ${h_{\tilde\mu}\ge\delta_{\min}\min_K(S_{\rm in}-Z)/\sqrt{1+Y^{-2}}>0}$ on $K$, whereas
$\tilde\mu^\top(\xb-x^\star)=(\bar Z-Z^\star)/\sqrt{1+Y^{-2}}<0$ because $Z$ increases strictly along every
admissible trajectory in $\Sigma$. By Corollary~\ref{cor:time_free}\ref{cor:2}, no such reverse transfer exists, so $\xb$ is never
revisited. Equivalently, $\xb-x^\star\notin\cone C_K$ for every compact $K\subset\Sigma$: the obstruction is
captured by Proposition~\ref{prop:average-velocity} and escapes only the reversal region of the particular covector $\lambda$. In
planar systems, such a certificate can be sought by a one-parameter scan of unit covectors.
\section{Discussion and Conclusion}
\label{sec:conclusion}

We derived necessary conditions for nonlocal return excursions
under zero-excluding input constraints: a barrier-reversal
condition, an average-velocity condition with a time-free
covector form, and explicit lower bounds on return time and
excursion radius. The oscillator and cable examples show that
local irreversibility does not preclude an exact nonlocal
return, while the purely cubic case demonstrates that such a
return need not be inherited from the linearization. Conversely,
the chemostat shows that a nonempty reversal region for one
covector is not sufficient.

The time bound is conservative because it relies on uniform
extrema over the visited set, but it remains computable from
the vector fields and prescribed workspaces alone and provides
useful screening information. Future work will seek
region-dependent bounds, constructive synthesis of admissible
returns, and extensions to state-dependent constraints and
higher-dimensional underactuated systems.

\bibliographystyle{IEEEtran}
\bibliography{cite}

\end{document}